\documentclass[preprint,12pt]{elsarticle}
\usepackage{amsmath,amssymb,amsfonts}
\usepackage{graphicx}
\usepackage{amsthm}
\usepackage{xcolor}
\usepackage{tikz}

\newcommand\dims{\dim_{\mathrm s}}
\newcommand\bx{\mathrm{box}}

\newtheorem{theorem}{Theorem}[section]
\newtheorem{lemma}[theorem]{Lemma}

\newtheorem{problem}{Problem}
\theoremstyle{remark}
\newtheorem{remark}[theorem]{Remark}

\begin{document}

\begin{frontmatter}

\title{Locally Sparse, Globally Complex: Hidden Dimension in Height-Two Posets}

\author[add1]{Marcin Witkowski}
\address[add1]{Adam Mickiewicz University, Pozna\'n, Poland.\\
\texttt{mw@amu.edu.pl}}

\begin{abstract}
Deleting comparabilities can increase the dimension of a poset dramatically: the
complete bipartite poset $K_{n,n}$ has dimension $2$, but deleting a perfect matching
from it produces the standard example $S_n$ of dimension $n$. The \emph{hidden
dimension} of a height-two poset is the largest dimension of a poset obtained from it
by deleting comparabilities. We study it for posets whose comparability graph contains
no $K_{t,t}$. If such a poset has dimension at most three, then its hidden dimension is
bounded in terms of~$t$. In dimension four, however, the hidden dimension can be
arbitrarily large, even if the comparability graph has large girth.  If the dimension may grow logarithmically with the number $n$ of
points, then the hidden dimension can even be a power of $n$.

Our main tool is an elementary counting lemma: every bipartite graph of average degree
$x$ has a subgraph whose poset has dimension greater than $x/20$. It also shows that
height-two posets on $n+n$ points without the standard example $S_3$ can have dimension
$\Omega(n^{1/3})$, and those without $S_4$ can have dimension $\Omega(n^{1/2})$, which
improves the best known bounds by a logarithmic factor.
\end{abstract}


\end{frontmatter}

\section{Introduction}\label{sec:intro}

The \emph{dimension} of a poset $P=(X,\le)$, introduced by Dushnik and
Miller~\cite{DushnikMiller}, is the smallest integer $r$ such that $\le$ can be
written as the intersection of $r$ linear orders on $X$. Such a family of linear
orders is called a \emph{realizer} of $P$; see Trotter's monograph~\cite{Trotter}
for background. A poset has \emph{height two} if its ground set
splits into a set $A$ of minimal elements and a set $B$ of maximal elements,
every comparability being a pair $a<b$ with $a\in A$ and $b\in B$. It is a height-two poset
\emph{on $n+n$ points} if $|A|=|B|=n$. Such posets correspond to bipartite graphs, and this
paper is about the relation between the two. All posets and graphs are finite.

\subsection{Hidden dimension}

\begin{figure}[t]
\centering
\begin{tikzpicture}[x=1.2cm,y=1.5cm,vtx/.style={circle,fill=black,inner sep=1.6pt}]
  \foreach \i in {1,...,4} {
    \node[vtx,label=below:{$a_{\i}$}] (a\i) at (\i,0) {};
    \node[vtx,label=above:{$b_{\i}$}] (b\i) at (\i,1) {};
  }
  \foreach \i in {1,...,4} {
    \foreach \j in {1,...,4} {
      \ifnum\i=\j
        \draw[dashed,gray] (a\i) -- (b\j);
      \else
        \draw (a\i) -- (b\j);
      \fi
    }
  }
\end{tikzpicture}
\caption{The complete bipartite poset $K_{4,4}$ has dimension $2$. Deleting the dashed
comparabilities, a perfect matching, leaves the standard example $S_4$ of dimension
$4$.}
\label{fig:standard}
\end{figure}
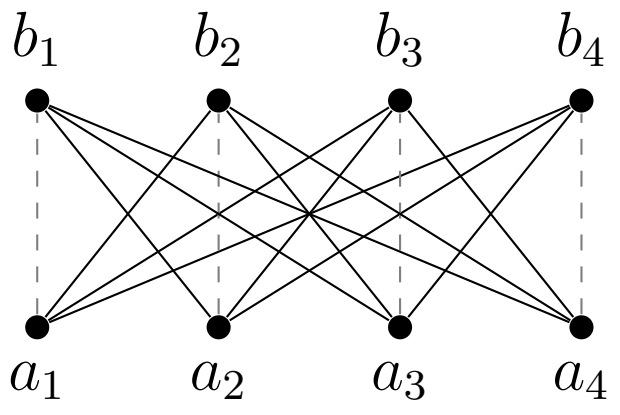

Dimension does not increase when passing to an induced subposet, but it can
increase dramatically when comparabilities are deleted. For $n\ge2$ the complete bipartite
poset $K_{n,n}$ has dimension $2$. Deleting a perfect matching from it produces the
\emph{standard example} $S_n$, in which $a_i<b_j$ if and only if $i\ne j$, and
$\dim(S_n)=n$~\cite{DushnikMiller}; see Figure~\ref{fig:standard}. For a height-two
poset $P$ we call the largest dimension of a poset obtained from $P$ by deleting
comparabilities the \emph{hidden dimension} of $P$ and denote it by $\dims(P)$. We call $P$
the \emph{host} of these posets. The example of $K_{n,n}$ shows that dense hosts
can hide the maximum possible amount of dimension, so the interesting question is
whether dimension can hide in \emph{locally sparse} hosts.

Sufficiently strong sparsity rules this out. Joret, Micek and
Wiechert~\cite{JoretMicekWiechert} proved that posets of bounded height whose
cover graphs lie in a class of bounded expansion~\cite{NesetrilOssona} have bounded dimension. So
the hidden dimension is bounded whenever the comparability graphs of the hosts range over a class of
bounded expansion. Here we only assume that the comparability graph does not contain a fixed
complete bipartite graph $K_{t,t}$; for $t=2$ this means that it has no $4$-cycle. Is the hidden
dimension then bounded in terms of $t$ and of the dimension of the host? Our first main result shows
that the answer changes between dimension three and dimension four. By the \emph{girth} of a
height-two poset we mean the girth of its comparability graph.

\begin{theorem}\label{thm:main}
Let $t\ge2$, and let $P$ be a height-two poset whose comparability graph contains no
$K_{t,t}$.
\begin{enumerate}
\item[(a)] If $\dim(P)\le2$, then $\dims(P)<4t$.
\item[(b)] If $\dim(P)\le3$, then $\dims(P)\le c(t)$, where $c(t)$ depends only on $t$.
\end{enumerate}
In dimension four there is no such bound, not even for posets of large girth:
\begin{enumerate}
\item[(c)] For every $g$ and all sufficiently large $n$ there is a height-two poset on $n+n$ points of
dimension $4$ and girth at least $g$ whose hidden dimension is $\Omega_g(\log n/\log\log n)$.
\end{enumerate}
\end{theorem}

In~(a) nothing smaller than $t$ is possible (Remark~\ref{rem:dim2}). Part~(b) combines
a theorem of Schnyder~\cite{Schnyder} on planar graphs, a theorem of
Dvo\v{r}\'ak~\cite{Dvorak} on graphs without induced subdivisions of a fixed graph, and the
theorem of Joret, Micek and Wiechert quoted above; we do not compute $c(t)$. Up to isolated points,
the posets in~(c) are induced subposets of the incidence poset of points and axis-parallel lines in a
grid, in which every point lies below the lines containing it. Their weak subposets of large
dimension, that is, the posets obtained by deleting points and comparabilities, are found by counting
and are not exhibited. If $g\ge8$, then none of them contains $S_3$, whose comparability graph is a
$6$-cycle. So their large dimension is not explained by standard examples.

Hosts of dimension $4$ with large average degree were known. By an observation of Tomon and
Zakharov~\cite[Claim~10]{TomonZakharov}, the incidence poset of points and rectangles in the plane has
dimension at most $4$ if its comparability graph contains no $4$-cycle. Basit, Chernikov,
Starchenko, Tao and Tran~\cite{BCSTT} found $n$ points and $n$ rectangles of this kind with
$\Omega(n\log n/\log\log n)$ incidences. For every girth, Tomon~\cite[Section~5]{TomonRamsey} obtained
$\Omega(n\log\log n)$ incidences, which improves a result of Davies~\cite{Davies}; our proof of~(c)
gives $\Omega_g(n\log n/\log\log n)$ for every girth~$g$. The main new ingredient, however, is the step
from large average degree to large hidden dimension.

{\L}uczak conjectured that large girth excludes hidden dimension: if a height-two poset
$P$ has dimension at least $d\ge13$ and girth at least $d^d$, then $\dim(P')\le\dim(P)$
for every weak subposet $P'$ of $P$~\cite[p.~6]{OG16}. We derive from~(c) that this is
false for every $d\ge13$, and that no lower bound on the girth in terms of $d$ makes it
true.

\begin{theorem}\label{thm:luczak}
For all integers $d\ge4$ and $g$ there is a height-two poset $P$ of dimension $d$ and
girth at least $g$ whose comparability graph is connected and which has a weak subposet
of dimension larger than $d$.
\end{theorem}

How fast can the hidden dimension grow with the size of the host? For every fixed $s\ge2$, hosts of
dimension at most $2s$ without $4$-cycles can have hidden dimension of order at least
$(\log n/\log\log n)^{s-1}$ (Remark~\ref{rem:boxes}). In every fixed dimension the growth is at most polylogarithmic if the comparability graphs contain no $K_{t,t}$
for some fixed~$t$ (Remark~\ref{rem:polylog}). If the dimension of the host may grow logarithmically,
however, then the hidden dimension can be a power of $n$.

\begin{theorem}\label{thm:ratio}
For every $\varepsilon>0$ there is $C$ such that for all sufficiently large $n$ there is a
height-two poset $P$ on $n+n$ points whose comparability graph contains no $4$-cycle, with
\[
   \dim(P)\ \le\ C\log n\qquad\text{and}\qquad \dims(P)\ \ge\ n^{1/4-\varepsilon} .
\]
\end{theorem}

\subsection{Standard examples}\label{sec:se}

A poset is \emph{$S_d$-free} if it does not contain $S_d$ as an induced subposet. In contrast
to posets with planar cover graphs~\cite{HodorMicekPilipczukSeweryn,BlakeHodorMicekSewerynTrotter},
height-two posets without $S_3$ can have arbitrarily large
dimension~\cite{FelsnerTrotter,BiroHamburgerPorTrotter}. Let $f(n,d)$ be the largest dimension
of an $S_d$-free height-two poset on $n+n$ points. How large the dimension of an $S_d$-free
poset on $n$ points can be is an open problem in Trotter's
survey~\cite[Section~5.2.2]{TrotterSurvey}. After work of Bir\'o et
al.~\cite{BiroHamburgerPor,BiroHamburgerKiersteadPorTrotterWang}, Hodor, Micek and
Trotter~\cite{HodorMicekTrotter} proved bounds which give, for fixed $d$,
\begin{equation}\label{eq:HMT}
\begin{aligned}
   f(n,d)&=O\bigl(n^{1-1/(2^{d-1}-1)}\log n\bigr) &&\text{for } d\ge3,\\
   f(n,d)&=\Omega\bigl(n^{1-1/(d-2)}/\log n\bigr) &&\text{for } d\ge4.
\end{aligned}
\end{equation}
For $d=4$ the lower bound already follows from a theorem of F\"uredi and
Kahn~\cite{FurediKahnSize} on the dimension of projective planes. For $d=3$ Hodor, Micek
and Trotter obtained a lower bound of order $n^{1/3}/\log n$ by counting the subgraphs of a
dense graph without $6$-cycles; we had found this bound independently. Our counting lemma
removes the logarithm in both cases.

\begin{theorem}\label{thm:fnd}
We have
\[
   f(n,3)\ \ge\ \Bigl(\frac1{20}-o(1)\Bigr)\,n^{1/3}\qquad\text{and}\qquad
   f(n,4)\ \ge\ \Bigl(\frac1{20}-o(1)\Bigr)\,n^{1/2} .
\]
\end{theorem}

\subsection{Method and organization}

Our lower bounds come from counting. Let $G$ be the comparability graph of a
height-two poset $P$, with the minimal elements $A$ on one side and the maximal elements
$B$ on the other. A linear order $L$ of $A\cup B$ \emph{reverses} an edge $ab$ of $G$,
where $a\in A$ and $b\in B$, if $b$ comes before $a$ in $L$. If deleting a set $F$ of
comparabilities from $P$ gives a poset of dimension at most $r$, then $F$ is the union of
$r$ sets of the form ``all edges reversed by $L$''. Such a set is determined by its degree
sequence. So there are few of them, and a weighted count shows that the large ones are too
rare for a typical set $F$ to be a union of few sets of this form. This gives our main tool
(Theorem~\ref{thm:count}): if $G$ has average degree $x$, then $\dims(P)>x/20$. This answers a
question of Wiechert and Joret~\cite[p.~6]{OG16} and confirms a conjecture of Joret, Micek, Ossona
de Mendez and Wiechert~\cite[Conjecture~19]{JMOW}. For these a simpler count with a slightly weaker
bound suffices, which is used in the companion paper~\cite{WitkowskiBE} to characterize classes of
bounded expansion by poset dimension.

We prove the counting lemma in Section~\ref{sec:counting}. Section~\ref{sec:hosts} contains
the constructions of hosts and the proofs of Theorem~\ref{thm:main}(c),
Theorem~\ref{thm:luczak} and Theorem~\ref{thm:ratio}, and Section~\ref{sec:upper} the proofs of
Theorem~\ref{thm:main}(a) and~(b). In Section~\ref{sec:sd} we prove Theorem~\ref{thm:fnd},
and Section~\ref{sec:problems} lists open problems.

\section{Preliminaries}\label{sec:prelim}

Let $G$ be a bipartite graph with parts $A$ and $B$. We write $P_G$ for the height-two poset
on $A\cup B$ in which $a<b$ if and only if $ab\in E(G)$, for $a\in A$ and $b\in B$. Isolated
points are allowed. Every height-two poset $P$ has this form, and $G$ is its comparability
graph, which we denote by $G_P$. A \emph{weak subposet} of $P$ is a poset obtained from $P$ by
deleting points and comparabilities. The weak subposets of $P_G$ are exactly the posets $P_H$
with $H\subseteq G$. Following Wiechert and Joret~\cite{OG16} we put
\[
   \dims(G):=\max\{\dim(P_H): H\subseteq G\},
\]
so that $\dims(P)=\dims(G_P)$. Here it suffices to consider spanning subgraphs, because $P_H$ is
an induced subposet of $P_{H'}$ if $H'$ arises from $H$ by adding isolated vertices.

We use the following standard facts~\cite{Trotter}: dimension does not
increase when passing to an induced subposet, deleting a point decreases it by at most
one, and $\dim(P^*)=\dim(P)$ for the dual $P^*$. The dimension of a disjoint union of posets is
the maximum of $2$ and the dimensions of the parts. A height-two poset on $k+k$ points has
dimension at most $k$ for $k\ge2$. Choosing the opposite bipartition in some components of $G$
replaces the corresponding components of $P_G$ by their duals, so $\dim(P_G)$ and $\dims(G)$ do
not depend on the bipartition.

The \emph{boxicity} $\bx(G)$ of a graph $G$ is the smallest $b\ge0$ such that $G$ is the
intersection graph of axis-parallel boxes in $\mathbb R^b$. Adiga, Bhowmick and
Chandran~\cite{AdigaBhowmickChandran} proved that every bipartite graph $G$ satisfies
\begin{equation}\label{eq:box}
   \dim(P_G)\ \le\ 2\,\bx(G)\qquad\text{if }\dim(P_G)\ge2 .
\end{equation}

\section{The counting lemma}\label{sec:counting}

\begin{figure}[t]
\centering
\begin{tikzpicture}[x=1.5cm,
  avtx/.style={circle,fill=black,inner sep=1.8pt},
  bvtx/.style={rectangle,fill=black,inner sep=2.3pt}]
  \node[bvtx] (v0) at (0,0) {};
  \node[avtx] (v1) at (1,0) {};
  \node[avtx] (v2) at (2,0) {};
  \node[bvtx] (v3) at (3,0) {};
  \node[avtx] (v4) at (4,0) {};
  \node[bvtx] (v5) at (5,0) {};
  \foreach \v/\name/\deg in {0/b_1/2,1/a_1/1,2/a_2/0,3/b_2/0,4/a_3/1,5/b_3/0} {
    \node[below=3pt] at (v\v) {$\name$};
    \node[below=17pt,gray] at (v\v) {\small $\deg$};
  }
  \draw[dashed,gray] (v1) to[bend left=45] (v3);
  \draw[dashed,gray] (v2) to[bend left=45] (v3);
  \draw[dashed,gray] (v2) to[bend left=40] (v5);
  \draw[dashed,gray] (v4) to[bend left=45] (v5);
  \draw[thick] (v0) to[bend left=45] (v1);
  \draw[thick] (v0) to[bend left=35] (v4);
\end{tikzpicture}
\caption{A linear order $L$ of $V(G)$, from left to right; $G$ is the $6$-cycle on
$a_1,a_2,a_3$ (dots) and $b_1,b_2,b_3$ (squares). The set $\rho_L$ consists of the two
solid edges, whose end in $B$ comes first. The degrees in $\rho_L$, shown below the
vertices, determine $\rho_L$ (Lemma~\ref{lem:degseq}).}
\label{fig:orientation}
\end{figure}
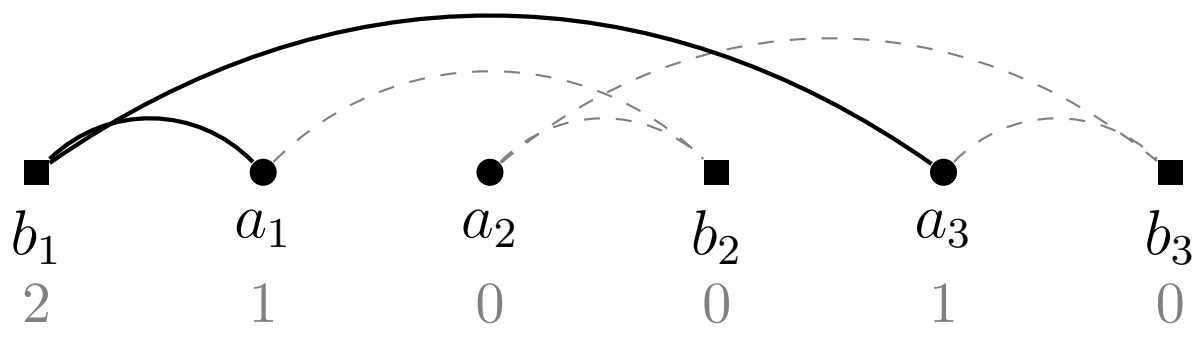

Let $G$ be a bipartite graph with parts $A$ and $B$. For a linear order $L$ of $V(G)$ let
\[
   \rho_L\ :=\ \{ab\in E(G):\ a\in A,\ b\in B,\ b<_L a\}
\]
be the set of edges of $G$ that are \emph{reversed} by $L$; see
Figure~\ref{fig:orientation}. Let $H$ be a spanning subgraph of $G$, and let
$L_1,\dots,L_r$ be a realizer of $P_H$. An edge $ab$ of $G$ with $a\in A$ and $b\in B$
belongs to $H$ if and only if $a<_{L_i}b$ for every $i$. Hence
\begin{equation}\label{eq:union}
   E(G)\setminus E(H)\ =\ \rho_{L_1}\cup\dots\cup\rho_{L_r} .
\end{equation}

\begin{lemma}\label{lem:degseq}
Let $G$ be a bipartite graph with $N$ vertices.
\begin{enumerate}
\item[(i)] If $\sigma\subseteq E(G)$ and $\rho_L$ have the same degree at every vertex,
then $\sigma=\rho_L$.
\item[(ii)] For $0<z<1$ we have $\sum_\rho z^{|\rho|}\le(1-\sqrt z)^{-N}$, where $\rho$
runs over the distinct sets $\rho_L$.
\end{enumerate}
\end{lemma}

\begin{proof}
(i) Suppose that $\sigma\ne\rho_L$. Colour the edges of $\rho_L\setminus\sigma$ red and
those of $\sigma\setminus\rho_L$ blue. There is at least one coloured edge, and every
vertex lies on equally many red and blue edges. For $a\in A$ and $b\in B$, a red edge $ab$
satisfies $b<_La$, and a blue one satisfies $a<_Lb$. Walk along a red edge from $A$ to $B$,
then along a blue edge from $B$ to $A$, and so on. The walk never gets stuck, and every
step goes down in $L$, which is impossible in a finite set.

(ii) By~(i), distinct sets $\rho$ have distinct degree sequences. Since
$2|\rho|=\sum_v\deg_\rho(v)$,
\[
   \sum_\rho z^{|\rho|}\ =\ \sum_\rho\prod_v(\sqrt z)^{\deg_\rho(v)}
   \ \le\ \prod_v\sum_{j\ge0}(\sqrt z)^{j}\ =\ (1-\sqrt z)^{-N}.\qedhere
\]
\end{proof}

If every edge is oriented from its $L$-smaller to its $L$-larger end, then (i) becomes the
known fact that an acyclic orientation is determined by its in-degrees; it gives the bound of
Manber and Tompa~\cite{ManberTompa} on the number of acyclic orientations. The new point
is~(ii), where large sets are counted with small weight.

\begin{theorem}[Counting lemma]\label{thm:count}
Every bipartite graph $G$ of average degree $x>0$ satisfies $\dims(G)>x/20$.
\end{theorem}

\begin{proof}
Let $N$ and $m=xN/2$ be the numbers of vertices and edges of $G$, and let
$r=\dims(G)\ge1$. We may assume that $x\ge20$, since otherwise $x/20<1\le r$. From
$m\le N^2/4$ we get $N\ge2x\ge40$. Every spanning subgraph $H$ of $G$ satisfies
$\dim(P_H)\le r$, so~\eqref{eq:union} holds for some linear orders $L_1,\dots,L_r$, with
repetitions if necessary.

Suppose that $r\le x/20=m/(10N)$. A spanning subgraph and its complement in
$G$ have $m$ edges together, so for at least half of the spanning subgraphs $H$ the left
side of~\eqref{eq:union} has at least $m/2$ elements. For such an
$H$, one of the sets on the right side, say $\rho$, satisfies $|\rho|\ge m/(2r)\ge5N$ and
$\rho\cap E(H)=\emptyset$. For a fixed $\rho$, exactly $2^{m-|\rho|}$ spanning subgraphs
$H$ satisfy $\rho\cap E(H)=\emptyset$. Since $2^{-|\rho|}=1.62^{-|\rho|}\,0.81^{|\rho|}$,
Lemma~\ref{lem:degseq}(ii) with $z=0.81$ gives
\[
   \frac12\ \le\sum_{|\rho|\ge5N}2^{-|\rho|}
   \ \le\ 1.62^{-5N}\sum_\rho0.81^{|\rho|}
   \ \le\ 1.62^{-5N}\cdot10^{N}\ <\ \Bigl(\frac{10}{11}\Bigr)^{N}\ <\ \frac12 ,
\]
a contradiction.
\end{proof}

\begin{remark}\label{rem:sharp}
Up to the constant, which we have not tried to optimize, the counting lemma is best possible:
for $k\ge2$ a disjoint union of copies of $K_{k,k}$ has average degree $k$ and hidden dimension
$k$. If $G$ has maximum degree $\Delta\ge2$, then $\dims(G)=O(\Delta\log\Delta)$ by a recent theorem
of Groenland, Montgomery, Nenadov and Sauermann~\cite{GMNS}. The lemma and all lower bounds derived
from it also hold for interval dimension, where interval orders replace the linear orders. Indeed,
place every $a\in A$ at the right end and every $b\in B$ at the left end of its interval, with $b$
first in case of a tie. Then the edges $ab$ of $G$ for which $a<b$ fails in the interval order form a
set $\rho_L$.
\end{remark}

\section{Hosts with large hidden dimension}\label{sec:hosts}

By the counting lemma, we need height-two posets of small dimension whose comparability graphs
are locally sparse but have large average degree.

\begin{lemma}\label{lem:grid}
Let $b,m\ge2$, and let $X=\{1,\dots,b\}^m$. Let $P$ be the height-two poset whose minimal
elements are the $b^m$ points of $X$, whose maximal elements are the $mb^{m-1}$ axis-parallel
lines of this grid, and in which every point lies below the $m$ lines containing it. Then
$\dim(P)\le4$.
\end{lemma}

\begin{figure}[t]
\centering
\begin{tikzpicture}[x=0.19cm,y=0.19cm]
  \fill[blue!12] (12,0) rectangle (15,27);
  \fill[red!12] (0,12) rectangle (27,15);
  \fill[green!18] (9,0) rectangle (18,9);
  \draw[gray!25] (0,0) grid[step=3] (27,27);
  \draw[gray!70] (0,0) grid[step=9] (27,27);
  \draw[blue!70!black,thick] (12,0) rectangle (15,27);
  \draw[red!70!black,thick] (0,12) rectangle (27,15);
  \draw[green!50!black,thick] (9,0) rectangle (18,9);
  \draw (0,0) rectangle (27,27);
  \foreach \x/\y in {0/0,1/9,2/18,3/3,4/12,5/21,6/6,7/15,8/24,9/1,10/10,11/19,12/4,
    13/13,14/22,15/7,16/16,17/25,18/2,19/11,20/20,21/5,22/14,23/23,24/8,25/17,26/26}
    \fill (\x+0.5,\y+0.5) circle (0.38);
  \node[below] at (13.5,0) {$L_1$};
  \node[left] at (0,13.5) {$L_2$};
\end{tikzpicture}
\caption{The $27$ points of the grid $\{1,2,3\}^3$, drawn at their positions in the
lexicographic order $L_1$ (from left to right) and in the colexicographic order $L_2$ (from
bottom to top). Every line of the grid is cut out by a rectangle. The three rectangles show
the lines $\{(2,2,*)\}$ (vertical strip), $\{(2,*,1)\}$ (square) and $\{(*,2,2)\}$
(horizontal strip).}
\label{fig:grid}
\end{figure}
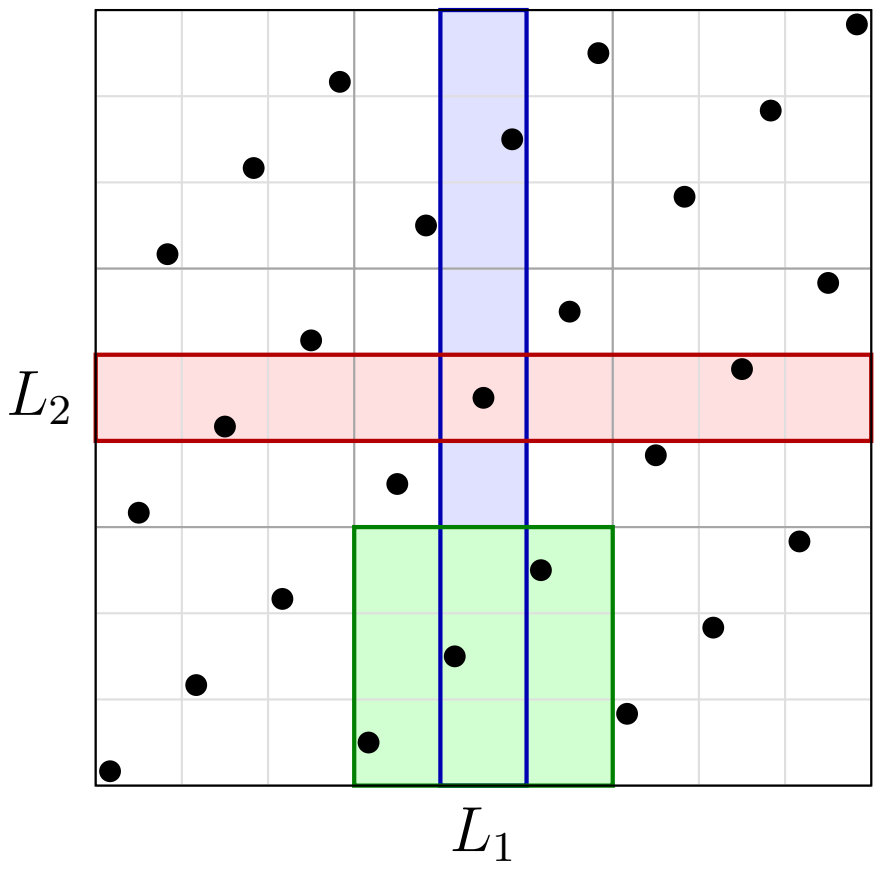

\begin{proof}
Let $L_1$ be the lexicographic order of $X$, and let $L_2$ be the colexicographic order, in which
the last letter counts most. The line in direction $i$ through a word $w\in X$ consists of all words
that have the same first $i-1$ letters as $w$ and the same last $m-i$ letters. The first condition
defines an interval of $L_1$, and the second an interval of $L_2$; see Figure~\ref{fig:grid}. So if
a point lies between two points of a line $\ell$, or is one of them, both in $L_1$ and in $L_2$,
then it belongs to $\ell$.

For each $L\in\{L_1,L_2\}$ let $L^+$ arise from $L$ by inserting every line immediately after its
$L$-largest point, and let $L^-$ arise from the reverse of $L$ by inserting every line immediately
after its $L$-smallest point. Ties between lines are broken arbitrarily. These four orders are linear
extensions of $P$. We check that no incomparable pair is ordered in the
same way by all of them. Two points are ordered oppositely by $L_1^+$ and $L_1^-$. If a point
$p$ precedes a line $\ell$ in all four orders, then in $L_1$ and in $L_2$ it lies between the
smallest and the largest point of $\ell$, or is one of them, so $p\in\ell$. A line $\ell$ cannot
precede a point $p$ in both $L_1^+$ and $L_1^-$, since then $p$ would be $L_1$-larger than all
points of $\ell$ and also $L_1$-smaller than all of them. If a line $\ell$ precedes a line
$\ell'\ne\ell$ in all four orders, then in $L_1$ and in $L_2$ all points of $\ell$ lie between the
smallest and the largest point of $\ell'$, or are among them. So $\ell\subseteq\ell'$, but
distinct lines have at most one point in common, a contradiction. Hence $\dim(P)\le4$.
\end{proof}

\begin{proof}[Proof of Theorem~\ref{thm:main}(c)]
We choose random points in a grid with very long lines. Let $h\ge4$ be an integer with
$2h\ge g$, let $m$ be large, and put $b:=m^{h+2}$. The poset $P$ of Lemma~\ref{lem:grid} has
$N:=mb^{m-1}$ lines and $b^m=Nb/m$ points. We keep all lines and choose every point independently with
probability $m/b$. So the expected number of chosen points is $N$.

A cycle of length $2k$ in the comparability graph of $P$ consists of $k$ points and $k$ lines. When we
go around it, every step from a point to the next one changes one coordinate. Consecutive steps change
different coordinates, since the lines are distinct, and every coordinate that is changed is changed at
least twice. So the number $s$ of these coordinates satisfies $2\le s\le k/2$. For given $s$ there are
at most $b^m$ choices for the first point, at most $m^sk^k$ choices for the coordinates that are
changed in the $k$ steps, and at most $b^{k-s}$ choices for their new values, because the last
change of every coordinate restores its value at the first point. Since $m\le b$, there are at most
$k\cdot k^kb^{m+k}(m/b)^2$ cycles of length $2k$. All points of such a cycle are chosen with
probability $(m/b)^k$. Hence the expected number of cycles of length at most $2h$ all of whose
points are chosen is at most
\[
   \sum_{k=4}^{h}k^{k+1}m^k\,b^m\Bigl(\frac mb\Bigr)^2\ \le\
   h^{h+2}m^{h}\cdot\frac{Nb}m\cdot\frac{m^2}{b^2}\ =\ h^{h+2}\,\frac Nm .
\]

We delete one point from each of these cycles. In some outcome at least $(1-h^{h+2}/m)N$ points
remain, and if there are more than $N$, we keep only $N$ of them. These points and all lines form an
induced subposet $Q$ of $P$ of girth greater than $2h\ge g$. It has at most $2N$ elements and, since
every point lies on $m$ lines, at least $(m-h^{h+2})N$ comparabilities. So its average degree is
at least $m-h^{h+2}$, and $\dims(Q)>(m-h^{h+2})/20$ by Theorem~\ref{thm:count}. As
$m\to\infty$, we have $\log N=(h+2+o(1))\,m\log m$, so this bound is of order $\log N/\log\log N$.
For given large $n$ we take the largest $m$ with $N\le n$ and add isolated points. This suffices,
because $\log N$ grows only by a factor $1+o(1)$ when $m$ increases by one.

The dimension of these posets is at most $4$ by Lemma~\ref{lem:grid}. They have no $4$-cycle, and for
large $n$ their hidden dimension exceeds the constant $c(2)$ of Theorem~\ref{thm:main}(b), which is
proved in Section~\ref{sec:upper}. So their dimension is exactly~$4$.
\end{proof}

The incidence graph of the points and lines of a grid also appears in a construction of
Tomon~\cite[Section~3]{TomonGeometric}, and a similar count of the short cycles in Cartesian powers
of graphs in~\cite[Section~5]{TomonGeometric}.

\begin{remark}[Higher dimension]\label{rem:boxes}
As in Lemma~\ref{lem:grid} one sees that the incidence poset of points and axis-parallel boxes in
$\mathbb R^s$ has dimension at most $2s$ if every box contains at least two of the points and
no two boxes have two points in common. By a construction of Chazelle~\cite{Chazelle} there are
$n$ points and $n$ boxes with $\Omega_s\bigl(n(\log n/\log\log n)^{s-1}\bigr)$ incidences such that no
two boxes have two points in common; see Chan and Har-Peled~\cite{ChanHarPeled}. Boxes with fewer
than two points can be deleted. So Theorem~\ref{thm:count} gives, for every fixed $s\ge2$,
height-two posets on $n+n$ points without $4$-cycles that have dimension at most $2s$ and hidden
dimension $\Omega_s\bigl((\log n/\log\log n)^{s-1}\bigr)$.
\end{remark}

\begin{proof}[Proof of Theorem~\ref{thm:luczak}]
By Theorem~\ref{thm:main}(c) there are a bipartite graph $G_1$ of girth at least $g$ with
$\dim(P_{G_1})=4$ and a subgraph $H\subseteq G_1$ with $\dim(P_H)>d$. The dimension of a disjoint
union is the maximum of $2$ and the dimensions of its parts, so we may replace $H$ by one of its
components and $G_1$ by the component containing it; then $\dim(P_{G_1})\le4$. Join $G_1$ and a
disjoint copy $H_2$ of $H$ by an edge between a vertex of $G_1$ in $A$ and a vertex of $H_2$ in
$B$. This does not create a cycle, so the girth is still at least $g$. Now delete the vertices of
$H_2$ one by one, always a leaf of a spanning tree that extends a spanning tree of $G_1$, so that
the graph stays connected. At the beginning the dimension of the
corresponding poset is larger than $d$, because it contains $P_{H_2}$. At the end it is at most
$4\le d$. In each step it decreases by at most one, so at some stage it equals $d$. Let $P$ be the
poset of this stage. It contains $P_{G_1}$, so $P_H$ is a weak subposet of $P$, and
$\dim(P_H)>d=\dim(P)$.
\end{proof}

For $d\ge13$ and $g=d^d$ this gives a counterexample to {\L}uczak's conjecture.

\begin{proof}[Proof of Theorem~\ref{thm:ratio}]
We order random sets by inclusion. We may assume that $\varepsilon<\frac14$, because the
statement gets stronger when $\varepsilon$ decreases. Let $D$ be an integer
that is large in terms of $\varepsilon$, put $\tau:=\frac1{16}\bigl(1+\frac3D\bigr)$, and let $r$ be
the least integer with $n^3\tau^r\le1$. Since $\tau$ is close to $\frac1{16}$, for large $n$ we have
$r\le(\frac34+\frac\varepsilon2)\log_2n$, so the number $x:=n2^{-r}$ is at least
$n^{1/4-\varepsilon/2}$.

Let $U$ be the union of $r$ disjoint blocks of $D$ elements each. Choose random sets
$a_1,\dots,a_n$ that contain exactly one element of every block, and random subsets $b_1,\dots,b_n$ of
$U$, all of them independently and uniformly. Let $P_0$ be the height-two poset with minimal
elements $a_1,\dots,a_n$ and maximal elements $b_1,\dots,b_n$ in which $a_i<b_j$ if and only if
$a_i\subseteq b_j$; equal sets count as different elements.

For $u\in U$ let $L_u$ list first the $a_i$ without $u$, then the $b_j$ without
$u$, then the $a_i$ with $u$, and finally the $b_j$ with $u$. This is a linear extension
of $P_0$. If $a_i$ and $b_j$ are incomparable, then $b_j$ precedes $a_i$ in $L_u$ for every
$u\in a_i\setminus b_j$. We add one more linear extension, in which all $a_i$ precede all $b_j$
and the order inside each of the two parts is opposite to that in one of the $L_u$. These orders
form a realizer, so $\dim(P_0)\le rD+1=O_\varepsilon(\log n)$.

The expected number of comparabilities in $P_0$ is $n^22^{-r}=nx$. Four elements
$a_i,a_{i'},b_j,b_{j'}$ form a $4$-cycle if and only if $a_i\cup a_{i'}\subseteq b_j\cap b_{j'}$. Since
$a_i$ and $a_{i'}$ agree in a given block with probability $1/D$, this happens with probability
\[
   \Bigl(\frac1D\cdot\frac14+\Bigl(1-\frac1D\Bigr)\frac1{16}\Bigr)^r\ =\ \tau^r .
\]
Given this, every other set $b_{j''}$ contains $a_i$ with probability $2^{-r}$, so the expected number
of comparabilities at $a_i$ is at most $2+x$, which is at most $2x$ for large $n$. From every $4$-cycle we delete the one of its two
elements $a_i,a_{i'}$ that has the smaller index. The expected number of comparabilities lost in this
way is at most $\frac{n^4}4\tau^r\cdot2x\le\frac12nx$. So some outcome gives an induced subposet $P$ of
$P_0$ without $4$-cycles that has at most $2n$ elements and at least $\frac12nx$ comparabilities. Its
average degree is at least $x/2$, so by Theorem~\ref{thm:count} its hidden dimension is greater than
$x/40\ge n^{1/4-\varepsilon}$ for large $n$. Finally, we add isolated points to get $n+n$ points.
\end{proof}

\section{Hosts of dimension two and three}\label{sec:upper}

\begin{proof}[Proof of Theorem~\ref{thm:main}(a)]
Let $L_1,L_2$ be a realizer of $P$. Since $A$ and $B$ are antichains, $L_2$ reverses the order
of $L_1$ on each of them. Let $a_1,a_2,\dots$ and $b_1,b_2,\dots$ be the elements of $A$ and
$B$ in the order of $L_1$. The set $\{i:a_i<_{L_1}b_j\}$ is an initial segment that grows with
$j$, and $\{i:a_i<_{L_2}b_j\}$ is a final segment that shrinks when $j$ grows. So there are
nondecreasing sequences $(w_j)$ and $(u_j)$ with
\begin{equation}\label{eq:band}
   a_ib_j\in E(G_P)\quad\Longleftrightarrow\quad w_j\le i\le u_j .
\end{equation}
Suppose that $a_ib_j$ and $a_{i'}b_{j'}$ are edges with $i'\le i$ and $j\le j'$. For
$i'\le i''\le i$ and $j\le j''\le j'$ we get
$w_{j''}\le w_{j'}\le i'\le i''\le i\le u_j\le u_{j''}$, so $a_{i''}b_{j''}$ is an edge as well.
Since $G_P$ contains no $K_{t,t}$, it follows that $i-i'\le t-2$ or $j'-j\le t-2$.

For every integer $h$ let $X_h$ be the set of the ends of all edges $a_ib_j$ with
$i+j=h$. If $a_ib_j$ and $a_{i'}b_{j'}$ are two of these edges with $i'\le i$, then
$i-i'=j'-j$, so this number is at most $t-2$. Hence $X_h$ contains at most $t-1$ vertices of
$A$ and at most $t-1$ vertices of~$B$. By~\eqref{eq:band} the neighbours of every vertex have
consecutive indices, so every vertex lies in consecutive sets $X_h$. Hence these sets, together
with one bag for each isolated vertex, form a path decomposition of $G_P$ of width at most
$2t-3$. So every subgraph $H$ of $G_P$ has treewidth at most $2t-3$. By a theorem of Chandran
and Sivadasan~\cite{ChandranSivadasan} the boxicity of a graph exceeds its treewidth by at most
$2$, and~\eqref{eq:box} gives $\dim(P_H)\le2(2t-1)<4t$.
\end{proof}

Bipartite graphs with the property~\eqref{eq:band} are called monotone by Dyer, Greenhill and
M\"uller~\cite{DyerGreenhillMuller}, who obtained the bound $2t-3$ for their pathwidth by a similar
argument.

\begin{remark}\label{rem:dim2}
The bound $4t$ cannot be replaced by anything smaller than $t$. The poset of $K_{t,t}$ minus an
edge has dimension $2$, its comparability graph contains no $K_{t,t}$, and $S_t$ is one of its weak
subposets.
\end{remark}

\begin{proof}[Proof of Theorem~\ref{thm:main}(b)]
Let $\dim(P)\le3$, and let $G=G_P$ with parts $A$ and $B$. We claim that no induced subgraph of
$G$ is a subdivision of $K_9$. Suppose that there is one. Five of its nine branch vertices lie
in the same part, and by duality we may assume that this part is $A$. These five vertices and the paths
between them form an induced subgraph $F$ of $G$ that is a subdivision of $K_5$ with all branch
vertices in~$A$. Every vertex of $F$ in $B$ is a subdividing vertex and has exactly two
neighbours in $F$. Moreover, $F$ has no $4$-cycle, because every cycle of $F$ contains at least
three branch vertices, all of them in~$A$. So $P_F$ is the incidence poset of the graph $J$ on
$V(F)\cap A$ in which two vertices are adjacent if they have a common neighbour in $F$: the vertices
of $J$ are its minimal elements, the edges of $J$ are its maximal elements, and a vertex lies below
the edges containing it. This $J$ is again a subdivision of $K_5$, so it is not planar, and its
incidence poset has dimension at least $4$ by Schnyder's theorem~\cite{Schnyder}. But $P_F$ is an
induced subposet of $P$, a contradiction.

By a theorem of Dvo\v{r}\'ak~\cite[Theorem~3]{Dvorak}, for all $r$ and $s$ the graphs that contain
none of $K_s$, $K_{s,s}$ and the subdivisions of $K_r$ as an induced subgraph form a class of
bounded expansion. We apply this with $r=9$ and $s=\max(3,t)$. So the comparability
graphs of all height-two posets of dimension at most $3$ without $K_{t,t}$ form a class of
bounded expansion, and so do all their subgraphs. By the theorem of Joret, Micek and
Wiechert~\cite{JoretMicekWiechert}, the posets $P_H$ with $H\subseteq G_P$ have dimension bounded
in terms of $t$.
\end{proof}

\begin{remark}[Fixed dimension]\label{rem:polylog}
For hosts of fixed dimension without a fixed $K_{t,t}$ the hidden dimension is at most
polylogarithmic. Fix $t\ge2$ and $T\ge1$. By Tomon and Zakharov~\cite[Claim~8 and
Theorem~12]{TomonZakharov}, a height-two poset on $N$ points of dimension at most $T$ without $K_{t,t}$
in its comparability graph has $O(N(\log N)^{T-1})$ comparabilities. For $t=2$ and $T\ge4$ they derive
the better bound $O(N(\log N)^{T-3})$ from a result of Scott and Wood~\cite{ScottWoodSeparation}. We
apply this to all induced subposets of such a poset $P$ on $n+n$ points. So $G_P$ and all its
subgraphs are $k$-degenerate with $k=O((\log n)^{T-1})$, and with $k=O((\log n)^{T-3})$ in the
second case. By Adiga, Chandran and Mathew~\cite[Theorem~1]{AdigaChandranMathew} a $k$-degenerate
graph on $N\ge2$ vertices has boxicity at most $(k+2)\lceil2e\ln N\rceil$. Now~\eqref{eq:box} gives
$\dims(P)=O((\log n)^{T})$, and $\dims(P)=O((\log n)^{T-2})$ in the second case.
\end{remark}

\section{Posets without large standard examples}\label{sec:sd}

The comparability graph of $S_d$ is $K_{d,d}$ minus a perfect matching. For $d=3$ this is the
$6$-cycle, and for $d\ge4$ it contains a $4$-cycle. So all weak subposets of a height-two poset
without $6$-cycles are $S_3$-free, and all weak subposets of a height-two poset without $4$-cycles
are $S_4$-free.

\begin{proof}[Proof of Theorem~\ref{thm:fnd}]
Let $q$ be a prime. Wenger~\cite{Wenger} constructed a $q$-regular bipartite graph without
$6$-cycles that has $q^3$ vertices on each side, and one without $4$-cycles that has $q^2$ vertices
on each side. By Theorem~\ref{thm:count} their hidden dimensions are greater than $q/20$. So
$f(q^3,3)>q/20$ and $f(q^2,4)>q/20$. Adding isolated points does not create a standard example, so
$f(n,3)$ and $f(n,4)$ are non-decreasing in $n$. By the prime number theorem there are primes
$q=(1-o(1))n^{1/3}$ with $q^3\le n$ and $q=(1-o(1))n^{1/2}$ with $q^2\le n$, and the bounds follow.
\end{proof}

\begin{remark}[Boolean and local dimension]\label{rem:bdim}
Counting also applies to the Boolean dimension of Ne\v{s}et\v{r}il and Pudl\'ak~\cite{NesetrilPudlak}
and to the local dimension of Ueckerdt~\cite{UeckerdtLocal,BosekGrytczukTrotter}. Let $G$ be Wenger's
graph without $6$-cycles, with $n=q^3$ vertices on each side. Its $2^{nq}$ spanning subgraphs
$H$ give $S_3$-free posets $P_H$ on the same $2n$ points. A poset of Boolean dimension at most $r$ is
determined by $r$ linear orders and a Boolean function of $r$ variables. So if all posets $P_H$ have
Boolean dimension at most $r$, then $nq\le r\log_2((2n)!)+2^r$, and hence
$r\ge(\frac43-o(1))\log_2n$. Since every poset on $2n$ points has Boolean dimension
$O(\log n)$~\cite{NesetrilPudlak}, the largest Boolean dimension of an $S_3$-free height-two poset on
$n+n$ points is $\Theta(\log n)$. Similarly, a poset on $2n$ points of local dimension at most $r$ is
determined by a word of length $O(rn)$ over an alphabet of $O(n)$ letters, in which the members of
a local realizer are written one after another. So some of the posets $P_H$ have local dimension
$\Omega(n^{1/3}/\log n)$.
\end{remark}

\begin{remark}[Adjacency posets]\label{rem:adj}
The adjacency poset of a graph $G=(V,E)$, introduced by Felsner and Trotter~\cite{FelsnerTrotter},
has two copies $V'$ and $V''$ of $V$ as ground set, and $x'<y''$ if and only if $xy\in E$. If $G$ is
bipartite, then this poset is the disjoint union of $P_G$ and its dual, so its dimension is
$\max\{2,\dim(P_G)\}$. Hence all our lower bounds hold for adjacency posets of bipartite graphs as
well.
\end{remark}

\section{Open problems}\label{sec:problems}

\begin{problem}\label{prob:polylog}
How fast can the hidden dimension of height-two posets on $n+n$ points of dimension $4$ without
$4$-cycles grow? By Theorem~\ref{thm:main}(c) and Remark~\ref{rem:polylog} the answer lies between
$\Omega(\log n/\log\log n)$ and $O((\log n)^2)$.
\end{problem}

\begin{problem}\label{prob:ratio}
How large can the ratio $\dims(P)/\dim(P)$ be for a height-two poset $P$ on $n+n$ points whose
comparability graph contains no $4$-cycle? Theorem~\ref{thm:ratio} gives the lower bound
$n^{1/4-o(1)}$. On the other hand, bipartite graphs on $n+n$ vertices without $4$-cycles are
$O(n^{1/2})$-degenerate~\cite{KST}, so $\dims(P)=O(n^{1/2}\log n)$ as in Remark~\ref{rem:polylog}.
\end{problem}

\begin{problem}\label{prob:dim3}
How large is the constant $c(t)$ in Theorem~\ref{thm:main}(b)? Is it polynomial in $t$, or even
linear as in dimension two?
\end{problem}

\begin{problem}[Hodor, Micek and Trotter~\cite{HodorMicekTrotter}]\label{prob:upper}
Determine the infimum $\gamma_d$ of all $\gamma$ with $f(n,d)=O(n^{\gamma})$. By
Theorem~\ref{thm:fnd} and~\eqref{eq:HMT} we have $1/3\le\gamma_3\le2/3$, and
$1-1/(d-2)\le\gamma_d\le1-1/(2^{d-1}-1)$ for $d\ge4$. For $d=3$ our method cannot give more than
$\gamma_3\ge1/3$, since graphs on $n$ vertices without $6$-cycles have $O(n^{4/3})$
edges~\cite{BondySimonovits}.
\end{problem}

\section*{Acknowledgements}

The author thanks Tomasz Łuczak for inspiring discussions on the counting results.

\section*{Declaration of generative AI and AI-assisted technologies in the writing process}

During the preparation of this work the author used Claude (Anthropic), a
generative AI assistant, for reviewing personal notes, earlier versions of the manuscript, searching
the literature, proposing and checking arguments and constructions, writing computer
programs that verify small cases, and drafting and editing parts of the text. Opus 5.6 significantly improved starting arguments and theorems, but base ideas comes from the author. After
using this tool, the author reviewed, verified and edited the content as needed and
takes full responsibility for the content of the publication.

\end{document}